\documentclass[11pt,letterpaper,reqno]{amsart}
\usepackage[T1]{fontenc}
\usepackage{lmodern}
\usepackage{tikz-cd}
\usepackage[a4paper,margin=28mm]{geometry}
\usepackage{amsmath,amssymb,amsthm,mathtools,mathrsfs,times}
\usepackage{booktabs,array}
\usepackage{microtype}
\usepackage[unicode,hidelinks]{hyperref}
\usepackage{enumitem}
\usepackage{fancyhdr}
\allowdisplaybreaks[1]
\numberwithin{equation}{section}
\newtheorem{theorem}{Theorem}[section]
\newtheorem{proposition}[theorem]{Proposition}
\newtheorem{lemma}[theorem]{Lemma}

\theoremstyle{definition}

\theoremstyle{remark}

\newcommand{\F}{\mathbb F}

\newcommand{\Z}{\mathbb Z}
\newcommand{\C}{\mathbb C}
\newcommand{\cF}{\mathcal F}

\newcommand{\cH}{\mathcal H}
\newcommand{\cN}{\mathcal N}
\newcommand{\mfrak}{\mathfrak m}

\newcommand{\Sh}{\mathcal S}

\newcommand{\genlegendre}[4]{%
  \genfrac{(}{)}{}{#1}{#3}{#4}%
  \if\relax\detokenize{#2}\relax\else_{\!#2}\fi
}
\newcommand{\legendre}[3][]{\genlegendre{}{#1}{#2}{#3}}

\DeclareMathOperator{\Span}{Span}
\DeclareMathOperator{\rank}{rank}
\DeclareMathOperator{\im}{im}
\DeclareMathOperator{\ord}{ord}

\title{Proportion of Hecke eigenforms with nonzero central $L$-values}
\author{Hui Xue}
\address{School of Mathematical and Statistical Sciences\\
Clemson University\\
Clemson, SC 29634\\
USA}
\email{huixue@clemson.edu}
\date{}


\begin{document}

\vspace{-1.6em}
\begin{abstract}
We use the Shimura lift modulo $2$ and the theory of modular forms modulo $2$ to obtain explicit lower bounds for the number of level-one Hecke eigenforms with nonvanishing quadratically twisted central $L$-values. For each fixed odd fundamental discriminant $D$, we prove an asymptotic nonvanishing proportion of at least $1/3$ as the weight tends to infinity through the admissible congruence class. For $D=1$, we further show that at least $\lfloor k/36\rfloor+1$ normalized eigenforms of weight $k$ have nonzero central $L$-values for every $k\ge12$ divisible by $4$. We also obtain explicit positive lower proportions for even fundamental discriminants.
\end{abstract}
\maketitle
\section{Introduction}

Let $D$ be a fundamental discriminant (including
$D=1$), and let $\chi_D(n)=\legendre[]{D}{n}$ denote the Kronecker symbol. Thus
\begin{equation} \label{eq:factorD}
|D|=2^{s} t,\qquad s=v_2(D)\in\{0,2,3\},\qquad t\ge1\text{\, odd and squarefree.}
\end{equation}
 Let $\ell\ge6$ be an integer satisfying 
$(-1)^\ell D>0$ and write $k=2\ell$.
In particular, $k\equiv0\pmod4$ for positive $D$, and
$k\equiv2\pmod4$ for negative $D$.

Let $\mathcal B_k$ be the set of normalized Hecke eigenforms in
$S_k(1)$, the space of cusp forms of weight $k$ and level one. Define the subspace
\begin{align}
 \cN_{D,k}
 &:=\Span_{\C}\{f\in\mathcal B_k:L(f\otimes\chi_D,k/2)\ne0\}.
 \nonumber
\end{align}
Here the  twisted $L$-function
$L(f\otimes\chi_D,s)=\sum_{n\ge1}\chi_D(n)a_f(n)n^{-s}$ has the central point at $s=\ell=k/2$.

Let $S_{\ell+1/2}(4)$ denote the space of  cusp forms of half-integral weight $\ell+1/2$ and level $4$. Its Kohnen plus subspace is \cite{Kohnen1980}
\[
 \cH_\ell:=S^+_{\ell+1/2}(4)
 =\left\{g\in S_{\ell+1/2}(4):
 a_g(n)=0\text{ if }(-1)^\ell n\equiv2,3\pmod4\right\}.
\]
On this subspace the $D$-th Shimura lift $\Sh_D(g)$ of $g\in\cH_{\ell}$ is given by the formula \cite[p.~251]{Kohnen1980}
\begin{equation}\label{eq:Shimura}
 a_{\Sh_D(g)}(n)=
 \sum_{b\mid n}\chi_D(b)b^{\ell-1}
 a_g\bigl(|D|(n/b)^2\bigr),\qquad n\ge1.
\end{equation}

Kohnen-Zagier \cite{KZ1981} showed that
\begin{equation} \nonumber
 \cN_{D,k}=\im\bigl(\Sh_D:\cH_\ell\longrightarrow S_k(1)\bigr).
\end{equation}
The proportion of nonvanishing is then given by
\[
\frac{\#\{f\in \mathcal B_k:L(f\otimes\chi_D,k/2)\ne0\}}{\#\mathcal B_k}
=
\frac{\dim_{\C}\cN_{D,k}}{\dim_{\C}S_k(1)}
\]
whenever \(S_k(1)\ne0\).
It is a folklore conjecture that $ \cN_{D,k}= S_k(1)$, implying that the proportion of nonvanishing should be $1$. There have been numerous works in this direction. 
Fomenko \cite{Fomenko2000} obtained a lower bound of order $k/(\log k)^2$ for the number of level-one eigenforms with nonvanishing (untwisted) central values. Lau–Tsang \cite{Lau-Tsang2005} showed a lower bound of the same order for each fixed fundamental discriminant $D$, as $k$ tends to infinity through the admissible congruence
class. For $D=1$,
 Luo  \cite{Luo2015} subsequently established a positive nonvanishing proportion without giving an explicit numerical lower bound. Later, Balkanova-Frolenkov \cite{BF2021} obtained an asymptotic lower proportion of $1/5$ for $D=1$. All these works study the moments of central $L$-values to obtain these nonvanishing bounds. However, in this paper, we take a completely different approach, which is based on the theory of  Shimura lift modulo $2$. 
We  want to point out that Kohnen \cite{Kohnen2023} also studied Shimura lift modulo $2$, although his goals and results were different from ours. More precisely, we establish three explicit lower bounds for the number of Hecke eigenforms $f\in \mathcal B_k$ with nonzero twisted central $L$-values $L(f\otimes \chi_D,\ell)$. The first two results address the  cases when the fundamental discriminant $D$ is odd: Theorem \ref{thm:odd-twisted} for a general odd $D$ and Theorem \ref{thm:untwisted} for $D=1$. The last result (Theorem \ref{thm:even-twisted}) addresses  the even $D$ case.

\begin{theorem}[Odd $D$]\label{thm:odd-twisted}
For every fixed odd fundamental discriminant $D$, as $k=2\ell$ tends to
infinity subject to $(-1)^\ell D>0$,
\begin{equation} \label{eq:mainasymp}
 \dim_{\C}\cN_{D,k}\ge\frac{k}{36}-O_D(\sqrt{k}).
\end{equation}
More explicitly, for $k\ge20$ such that $(-1)^\ell D>0$,
\begin{equation}\label{eq:explicitmain}
 \dim_{\C}\cN_{D,k}\ge
 \frac{k}{36}-2\sqrt{|D|k}-\log_4 k-3.
\end{equation}
\end{theorem}

When $D=1$ and thus $4\mid k$,  we  obtain the following cleaner lower bound.
\begin{theorem}[$D=1$]\label{thm:untwisted}
For every $k\ge12$ with $k\equiv0\pmod4$,
\begin{equation}\label{eq:untwistedmain}
 \dim_{\C}\cN_{1,k}\ge\left\lfloor\frac{k}{36}\right\rfloor+1.
\end{equation}
\end{theorem}

When $D$ is even, a weaker lower bound can similarly be obtained. In Section \ref{sec:evenD}, we explain how to adapt the proof for odd discriminants to obtain a lower bound for even discriminants.
\begin{theorem}[Even $D$] \label{thm:even-twisted}
For every fixed even fundamental discriminant $D$, as $k=2\ell$ tends
to infinity subject to the condition $(-1)^\ell D>0$,
\begin{equation}
\dim_{\C}\cN_{D,k}
 \ge \frac{k}{36\cdot2^{v_2(D)}}-O_D(\sqrt{k}).
 \label{eq:even}
\end{equation}
In particular,
\begin{equation}
 \dim_{\C}\cN_{D,k}\ge
 \begin{cases}
 k/144-O_D(\sqrt{k}),&v_2(D)=2,\\
 k/288-O_D(\sqrt{k}),&v_2(D)=3.
 \end{cases}
 \nonumber
\end{equation}
\end{theorem}

Since $\dim S_k(1)=k/12+O(1)$, Theorems \ref{thm:odd-twisted} and \ref{thm:even-twisted} give asymptotic lower nonvanishing proportions of $1/3$, $1/12$, and $1/24$ according as $D$ is odd, $v_2(D)=2$, or $v_2(D)=3$. In particular, when $D=1$,  the proportion of nonvanishing is more than $1/3$ for every $k\ge12$ divisible by $4$. Therefore, this paper improves the aforementioned results with a new method.

We give an overview of the paper. Section \ref{sec:NS}  collects some fundamental facts on modular forms modulo $2$, mostly from Nicolas-Serre \cite{NS-order-2012,NS-structure-2012}. The ultimate goal is to establish lower bounds for the ranks of certain linear maps on $\F_2[[q]]$ in Proposition \ref{prop:loss}.  Section \ref{sec:integral-form} is devoted to constructing an explicit set of half-integral weight modular forms in $\cH_{\ell}\cap \Z[[q]]$. This set is linearly independent and has cardinality asymptotic to $\dim \cH_{\ell}\sim k/12$. In Section \ref{sec:independence}, we apply Proposition \ref{prop:loss} to show that
the reductions modulo \(2\) of Shimura lifts of this set span a  subspace in $\F_2[[q]]$ that satisfies the desired dimension bound. This in turn proves Theorem \ref{thm:odd-twisted}. Finally, in Sections \ref{sec:D1} and \ref{sec:evenD}, we refine and adjust the arguments in Section \ref{sec:independence} to prove Theorems \ref{thm:untwisted} and \ref{thm:even-twisted}, respectively.

\section{Modular forms modulo \texorpdfstring{$2$}{2}} \label{sec:NS}

In this section we give a brief account of the theory of modular forms modulo $2$, following Nicolas-Serre \cite{NS-order-2012,NS-structure-2012}. 
Let $\delta\in \F_2[[q]]$ denote the reduction modulo $2$ of the modular discriminant $\Delta$: 
\begin{equation*} 
 \delta(q)=\Delta(q)\bmod2
 =\sum_{n\ge1,\ n\text{ odd}}q^{n^2}.
\end{equation*}
In particular, $\delta^u$ is supported on the residue class $u\pmod8$
when $u$ is odd. 
A modular form modulo $2$ of level one is a polynomial $f(\delta)$ with coefficients in $\F_2$, which is identified as a formal power series in $q$ with coefficients in $\F_2$.
We use the following subspaces of $\F_2[\delta]$
\[
 \cF=\Span_{\F_2}\{\delta,\delta^3,\delta^5,\ldots\},\qquad
 \cF_t=\Span_{\F_2}\{\delta^u:u>0,\ u\equiv t\pmod8\}
\]
for odd $t\ge1$, and for integers $B\ge0$
\begin{equation} \label{eq:B-space}
 \cF[B]:=\Span_{\F_2}\{\delta^u:1\le u\le B,\ u\text{ odd}\}, \qquad \cF_t[B]:=\cF[B]\cap\cF_{t}.
\end{equation}
We set $\cF[0]=0$.  The support of $f=\sum_{n\ge 1} a_f(n) q^n\in q\F_2[[q]]$ is defined as 
\[\operatorname{Supp}(f):=\{n\ge1: a_f(n)\ne0\}.\]
Since odd squares are congruent to $1$ modulo $8$, every element of $\cF_r$ is supported on indices congruent to $r$ modulo $8$, and $\cF_r=\cF_t$ provided that $r\equiv t\pmod{8}$.

For an odd prime $p$, the Hecke operator $T_p$ on $\cF$ satisfies (Nicolas-Serre \cite[Section~2.2]{NS-order-2012})
\begin{equation*} 
 a_{T_pf}(n)=a_f(pn)+a_f(n/p),
\end{equation*}
where a nonintegral indexed coefficient is zero. Thus
$T_p\cF_r\subseteq\cF_{pr}$ and the spaces $\cF[B]$ are Hecke stable. Modulo $2$, the usual relations among odd-index Hecke operators become
\begin{equation}\label{eq:heckerel}
 T_{p^{j+1}}=T_pT_{p^j}+T_{p^{j-1}},\qquad
 T_mT_n=T_{mn}\quad((m,n)=1),\qquad
 a_{T_nf}(1)=a_f(n).
\end{equation}

For an odd integer $u=\sum_{i\ge0}\epsilon_i2^i$ in binary form, following the notation in \cite[Section~4.1]{NS-order-2012}, define
\begin{equation*} 
 n_3(u)=\sum_{i\ge0}\epsilon_{2i+1}2^i,\quad
 n_5(u)=\sum_{i\ge0}\epsilon_{2i+2}2^i,\quad
 h(u)=n_3(u)+n_5(u).
\end{equation*}
For $B\ge1$ let
\begin{equation}\label{eq:LB}
 L(B):=1+\max_{1\le u\le B,\ u\text{ odd}}h(u),
 \qquad L(0)=0.
\end{equation}

We cite the following results of Nicolas-Serre \cite{NS-order-2012,NS-structure-2012}, with their original
numbering:
\begin{enumerate}[label=\textup{(NS\arabic*)},leftmargin=4.3em]
\item \cite[Theorem~5.1]{NS-order-2012}: every nonzero $f\in\cF$ satisfies
$T_3^aT_5^bf=\delta$ for suitable $a,b\ge0$. Its exact nilpotence formula
and the estimate in \cite[Section~4.1]{NS-order-2012} imply
\begin{equation}\label{eq:nilbound}
 (T_3,T_5)^{L(B)}\cF[B]=0,\qquad L(B)<\tfrac32\sqrt {B}\quad (B\ge1).
\end{equation}
\item  \cite[Theorem~4.1]{NS-structure-2012}: the completed odd Hecke algebra on $\cF$ is
\begin{equation*} 
 R=\F_2[[x,y]],\qquad x=T_3,\quad y=T_5,\qquad \mfrak=(x,y).
\end{equation*}
\item  \cite[Proposition~3.1 and Corollary~3.2]{NS-structure-2012}: if $R/I_B$
is the image algebra on $\cF[B]$, then
\begin{equation*} 
 \cF[B]^*\simeq R/I_B
\end{equation*}
as $R$-modules, generated  by the first-coefficient functional on $\cF[B]$:
\[f\mapsto a_{f}(1).\] In particular, \eqref{eq:nilbound} gives
$\mfrak^{L(B)}\subseteq I_B$.
\end{enumerate}

The remainder of this section is devoted to establishing Proposition \ref{prop:loss}.  Roughly speaking, it asserts that the linear map $\mathscr A_t$ that
extracts coefficients of forms in $\cF_t[B]$ at indices $tn^2$ for odd $n$ has a relatively large rank. First note the following result that  detects vanishing of a modular form modulo $2$ through its odd square coefficients.

\begin{lemma}\label{lem:squares}
If $f\in\cF_1$ and $a_f(n^2)=0$ for every odd $n\ge1$, then $f=0$.
\end{lemma}
\begin{proof}
Suppose on the contrary that $f\ne0$. By (NS1), $T_3^aT_5^b(f)=\delta$ for some $a,b\ge0$.
Since $f,\delta\in\cF_1$, we have $3^a5^b\equiv1\pmod8$, so both $a$ and
$b$ are even. By \eqref{eq:heckerel}, for $j\ge0$
\[
 T_p^{2j}\in\Span_{\F_2}\{T_1,T_{p^2},\ldots,T_{p^{2j}}\}.
\]
Since $a$ and $b$ are even, the Hecke relations \eqref{eq:heckerel} express $T_3^aT_5^b$ as a finite $\F_2$-linear combination
\[
T_3^aT_5^b=\sum_{{n\ge1,\text{ odd}}}c_nT_{n^2}.
\]
Therefore
\[
1=a_\delta(1)
=a_{T_3^aT_5^bf}(1)
=\sum_{\substack{n\ge1\\n\text{ odd}}}c_n a_f(n^2)
=0,
\]
a contradiction.
\end{proof}

More generally, for an odd squarefree integer $t\ge1$ and $f\in \cF_{t}$ define
\begin{align}
\mathscr{S}
:=
\prod_{{n\ge1,\text{ odd}}}\F_2,
\qquad
\mathscr{A}_t:\cF_t\longrightarrow\mathscr{S},
\qquad
\mathscr{A}_t(f):=(a_f(tn^2))_{n\ge1,\,n\text{ odd}}. \label{eq:At-def}
\end{align}

\begin{lemma} \label{lem:twistkernel}
For $B\ge0$ and odd squarefree $t\ge1$,
\begin{equation*} 
 \ker\mathscr A_t|_{\cF_t[B]}=\ker T_t|_{\cF_t[B]}.
\end{equation*}
\end{lemma}
\begin{proof}
Since $t$ is squarefree, for every odd $n\ge1$,  formula \eqref{eq:heckerel} gives
\begin{equation}\label{eq:Ttsquare}
 a_{T_tf}(n^2)=a_{T_{n^2} T_t(f)}(1)=\sum_{b\mid(t,n)}a_f\bigl(t(n/b)^2\bigr).
\end{equation}
Also $T_t(f)\in\cF_1$ for $f\in \cF_t$, since $T_t\cF_t\subseteq \cF_{t^2}$ and $t^2\equiv1\pmod8$.
If $\mathscr A_t(f)=0$, then \eqref{eq:Ttsquare} implies  $a_{T_t(f)}(n^2)=0$ for all odd $n\ge1$. Applying Lemma~\ref{lem:squares} to $T_t(f)\in \cF_1$ gives 
$T_t(f)=0$. Conversely, if $T_t(f)=0$, the term corresponding to $b=1$, namely $a_f(tn^2)$ in the sum of
\eqref{eq:Ttsquare} is expressed as a linear combination of $a_f(tm^2)$ for smaller $m\mid n$ and thus an induction on $n$ shows $a_f(tn^2)=0$ for every
odd $n\ge1$.
\end{proof}

After identifying the completed odd Hecke algebra  with $ R$ (NS2), we define the $\mathfrak m$-adic order of $T_t$
\begin{equation}\label{eq:nut}
 \nu_t=\ord_{\mfrak}(T_t).
\end{equation}

\begin{lemma}
For odd squarefree $t\ge1$:
\begin{equation}\label{eq:nuheight}
 0\le\nu_t\le h(t)<\tfrac32\sqrt t-1,
 \qquad\nu_1=0.
\end{equation}
\end{lemma}
\begin{proof}
Since $a_{T_t\delta^t}(1)=a_{\delta^t}(t)=1$, we have $T_t\ne0$ and thus $\nu_t<\infty$. By \eqref{eq:LB} and \eqref{eq:nilbound}, we have $h(t)\le L(t)-1<\frac{3}{2}\sqrt{t}-1$.
Finally, $\mfrak^{h(t)+1}$ annihilates $\delta^t$ by (NS1), so
$T_t\notin\mfrak^{h(t)+1}$, or equivalently, $\nu_t\le h(t)$.      
\end{proof}

An explicit counting of the number of monomials in $R=\F_2[[x,y]]$ establishes the next result.
\begin{lemma} \label{lem:length}
For $0\ne T\in\F_2[[x,y]]$ of $\mathfrak m$-adic  order $\nu$ and $L\ge1$,
\[
 \dim_{\F_2}R/(\mfrak^L,T)=\begin{cases}\nu L-\frac{\nu(\nu-1)}{2} & L\ge\nu,\\
 \frac{L(L+1)}{2} & L<\nu.
 \end{cases}
\]
Consequently, 
\[
\dim_{\F_2}R/(\mfrak^L,T)\le \nu L.
\]
\end{lemma}
\begin{proof}
    If $L<\nu$, then $T\in\mathfrak m^L$, so  $R/(\mfrak^L,T)=R/\mathfrak m^L$ is of dimension $L(L+1)/2$. If $L\ge\nu$, multiplication by $T$ induces an injection
\[
R/\mathfrak m^{L-\nu}\longrightarrow R/\mathfrak m^L,
\]
since $\operatorname{ord}_{\mathfrak m}(Tu)=\nu+\operatorname{ord}_{\mathfrak m}(u)$ for nonzero $u$. Its cokernel is $R/(\mathfrak m^L,T)$, whose dimension is
\[
\frac{L(L+1)-(L-\nu)(L-\nu+1)}2
=\nu L-\frac{\nu(\nu-1)}2,
\]
as desired.
\end{proof}

Let $r_t\in\{1,3,5,7\}$ represent $t\pmod8$, and define for $B\ge0$
\begin{equation}
 M_t(B):=\#\{1\le u\le B:u\equiv t\pmod8\}
       =\left\lfloor\frac{B+8-r_t}{8}\right\rfloor.
 \label{eq:Mt}
\end{equation}
It is clear from \eqref{eq:B-space} that
\[
M_t(B)=\dim \cF_t[B].
\]

\begin{proposition}\label{prop:loss}
For $B\ge0$ and odd squarefree $t\ge1$,
\begin{equation*} 
 \dim_{\F_2}\ker(T_t|_{\cF_t[B]})\le\nu_tL(B).
\end{equation*}
Consequently,
\begin{equation}\label{eq:twistrank}
 \rank_{\F_2}(\mathscr A_t|_{\cF_t[B]})
 \ge  M_t(B)-\nu_tL(B).
\end{equation}
\end{proposition}
\begin{proof}
The assertion is trivial for $B=0$. For $B\ge1$, by (NS3), the transpose (or dual) of $T_t$ is the multiplication by $T_t$ on
$R/I_B$. Nullity equals the dimension of the cokernel of the transpose,
so Lemma \ref{lem:length} implies
\[
 \dim\ker(T_t|_{\cF_t[B]})\le  \dim\ker(T_t|_{\cF[B]})
 =\dim R/(I_B,T_t)
 \le\dim R/(\mfrak^{L(B)},T_t)
 \le\nu_tL(B).
\]
Lemma \ref{lem:twistkernel}, together with $M_t(B)=\dim \cF_t[B]$, proves \eqref{eq:twistrank}.
\end{proof}

\section{Half-integral weight forms with prescribed reductions} \label{sec:integral-form}

In this section, we construct a linearly independent family of forms in $\cH_\ell\cap\mathbb Z[[q]]$ whose cardinality is asymptotic to $\dim \cH_\ell$.  In Section \ref{sec:independence}, we study the reductions of their Shimura lifts modulo $2$ and apply Proposition \ref{prop:loss} to obtain the desired lower bound for $\dim_{\C}\cN_{D,k}$.

Recall the normalized (integral weight) Eisenstein series
\[
 E_4=1+240\sum_{n\ge1}\sigma_3(n)q^n,\quad
 E_6=1-504\sum_{n\ge1}\sigma_5(n)q^n,\quad
 E_2=1-24\sum_{n\ge1}\sigma_1(n)q^n.
\]
 Set
\[
 A_4=E_4(4z),\qquad A_6=E_6(4z),\qquad
 \Delta_4=\Delta(4z),\qquad
 \theta=\sum_{n\in\Z}q^{n^2}.
\]
All these forms have integer coefficients, and  modulo $2$ (as elements in $\F_2[[q]]$)
\begin{equation*} 
 \overline{A_4}=\overline{A_6}=\overline\theta=1,
 \qquad\overline{\Delta_4}=\delta(q^4)=\delta^4.
\end{equation*}
For $h\in\mathbb Z[[q]]$, we write $\overline h$ for its coefficientwise reduction modulo $2$.

When $D>0$, we introduce the following input forms.
For modular forms $F$ and $G$ of weights $a$ and $b$, respectively, their first Rankin-Cohen bracket is defined as
\[
[F,G]_1
=
a F\,\mathcal{D}G-b(\mathcal{D}F)G,
\qquad
\mathcal{D}=\frac1{2\pi i}\frac{d}{dz}
=q\frac{d}{dq}.
\]
Now, let
\begin{equation*}
 U_6=\frac18[A_4,\theta]_1\in S^+_{13/2}(4).
\end{equation*}
Since
\begin{equation*} 
 U_6=A_4\sum_{n\ge1}n^2q^{n^2}
      -60\theta\sum_{m\ge1}m\sigma_3(m)q^{4m},
\end{equation*}
we have  $U_6\in\Z[[q]]$  and
\begin{equation*} 
 U_6=q+O(q^4),\qquad \overline U_6=\delta.
\end{equation*}

When $D<0$, we need the following input forms.
Let
\[
 F_2(z)=\sum_{n\ge1,\ n\text{ odd}}\sigma_1(n)q^n,
 \qquad \Psi=\theta^7-14\theta^3F_2.
\]
Note that $F_2$ is a modular form of weight $2$ for $\Gamma_0(4)$.
The form $\Psi$ is the normalized weight-$7/2$ Cohen Eisenstein series
in the plus space, which is essentially the form $\mathscr{H}_3$ in Cohen \cite{Cohen1975}. 

\begin{lemma}
It holds that
\begin{equation}\label{eq:U9}
 U_9:=\frac1{672}[A_4,\Psi]_1
     =\theta^3F_2^3(\theta^4-16F_2)
     \in S^+_{19/2}(4)\cap\Z[[q]].
\end{equation}
\end{lemma}
\begin{proof}
By Cohen \cite{Cohen1975}, the full space
$M_{19/2}(4)$ has a basis consisting of
\[
 \theta^{19},\quad\theta^{15}F_2,\quad\theta^{11}F_2^2,
 \quad\theta^7F_2^3,\quad\theta^3F_2^4,
\]
with successive initial $q$-orders $0,1,2,3$ and $4$, respectively. Both sides of
\eqref{eq:U9} have coefficients $0,0,0,1,-2$ at $q^0,\ldots,q^4$.
For the Rankin-Cohen bracket side, use
\[\Psi=1+56q^3+126q^4+O(q^5), \qquad \text{and}\quad  A_4=1+240q^4+O(q^8).\]
These five coefficients determine the form, proving the identity.
The other assertions are clear.
\end{proof}

For odd $n$, $\sigma_1(n)$ is odd precisely when $n$ is a square, by
pairing its divisors. Thus
\begin{equation*} 
 \overline F_2=\delta,\qquad
 \overline\Psi=1,\qquad
 U_9=q^3+O(q^4),\qquad\overline U_9=\delta^3.
\end{equation*}

Finally, we construct integral-coefficient test forms in $\cH_\ell$.
Set
\begin{equation}\label{eq:J}
 J=\max\left\{0,\left\lfloor\frac{\ell-7}{3}\right\rfloor\right\}.
\end{equation}
For each admissible label $j\le J$ 
in the following table, let $W_j$ be the corresponding initial form. Thus the admissible labels satisfy
 $j\equiv0,1\pmod{4}$ when $D>0$, and $j\equiv0,3\pmod{4}$ when $D<0$. 

\begin{center}
\renewcommand{\arraystretch}{1.35}
\begin{tabular}{@{}llll@{}}
\toprule
Sign & Labels & Initial form $W_j$ & Weight parameter $b_j$\\
\midrule
$D>0$ & $j\equiv1\ (4)$ & $U_6\Delta_4^{(j-1)/4}$ & $3j+3$\\
$D>0$ & $4\mid j$ & $\theta\Delta_4^{j/4}$ & $3j$\\
$D<0$ & $j\equiv3\ (4)$ & $U_9\Delta_4^{(j-3)/4}$ & $3j$\\
$D<0$ & $4\mid j$ & $\Psi\Delta_4^{j/4}$ & $3j+3$\\
\bottomrule
\end{tabular}
\end{center}
From its construction it is clear that $W_j\in \cH_{b_j}$, 
and it reduces to $\delta^j$ modulo $2$. Since $j\le J$, the difference $\ell-b_j$ is even and at
least $4$, because
\[
b_j\le3j+3\le3J+3\le\ell-4.
\]
 Choose (any) pair $\alpha_j,\beta_j\in\Z_{\ge0}$ with
$4\alpha_j+6\beta_j=\ell-b_j$, and construct from $W_j$ a form $g_j$ of the desired half-integral weight $\ell+1/2$: 
\begin{equation*} 
 g_j=W_jA_4^{\alpha_j}A_6^{\beta_j}
 \in\cH_\ell\cap\Z[[q]].
\end{equation*}
Note that such a choice exists for every even integer at least $4$:
use $\beta_j=0$ in residue class $0\pmod4$, and $\beta_j=1$ in
residue class $2\pmod4$. So
\begin{equation*} 
 g_j=q^j+O(q^{j+1}),\qquad\overline g_j=\delta^j,
\end{equation*}
and thus all forms $g_j$ are linearly independent.  For each fixed $D$, the family $\{g_j\}_j$ contains  $\frac{J}2+O(1)\sim \frac{k}{12}$ forms. 

\section{Independence of different \texorpdfstring{$2$}{2}-adic layers} \label{sec:independence}

This section is devoted to the proof of Theorem \ref{thm:odd-twisted}, assuming that $D$ is odd and thus $t=|D|$ is odd squarefree. 
linear independence modulo $2$ of integral-coefficient Fourier series implies linear independence in characteristic zero. Consequently,
\[\dim_{\C} \cN_{D,k}\ge\dim  \operatorname{span}_{\F_2}\{\overline{\Sh_D(g_j)}\}_j,\] 
where $j$  ranges over the admissible labels $1\le j\le J$ given in Section \ref{sec:integral-form}. Thus, the main task is  to lower bound the latter. We first use the following lemma to discard labels that cannot contribute to the reduced  Shimura lift image.

\begin{lemma} \label{lem:nonzero-j}
    Suppose $|D|=t$ is odd squarefree, and let $g\in\cH_\ell\cap \Z[[q]]$ satisfy $\overline{g}=\delta^j$ for some integer $j\ge1$. Then 
    \[
    \overline{\Sh_D(g)}=0
    \]
    unless
    \[   
j=4^a u,
\qquad a\ge0,\qquad u\ge1,\qquad u\equiv t\pmod8.
    \]
When these conditions hold,
    \[
\operatorname{Supp}\bigl(\overline{\Sh_D(g)}\bigr)
\subseteq \{n\ge1:v_2(n)=a\}.
\]
\end{lemma}
\begin{proof}
We write $j=2^r u$ with $u$ odd and $r\ge0$. Then
\[
\overline g(q)=\delta(q)^j=\delta(q^{2^r})^u.
\]
Since $\delta^u$ is supported on indices congruent to $u \pmod8$, it follows that
\begin{equation}
a_{\overline g}(N)\ne0
\quad\Longrightarrow\quad
v_2(N)=r
\quad\text{and}\quad
N/2^r\equiv u\pmod8. \label{eq:g-coefficient}
\end{equation}
Because $\ell-1>0$, the terms with even $b$ in \eqref{eq:Shimura} vanish modulo $2$. For odd $b$, the factor $\chi_D(b)b^{\ell-1}$ reduces to $1$ precisely when $(b,t)=1$. Thus, writing an index as $n=2^h m$ with $m$ odd, \eqref{eq:Shimura} gives
\begin{equation} \label{eq:reduce-Shimura}
a_{\overline{\Sh_D(g)}}(n)=a_{\overline{\Sh_D(g)}}(2^h m)
=
\sum_{\substack{b\mid m\\(b,t)=1}}
a_{\overline g}\!\left(2^{2h}t(m/b)^2\right).
\end{equation}
Every index $2^{2h}t(m/b)^2$ of $\overline{g}$ in this sum has $2$-adic valuation $2h$, and its odd part is 
\[
t(m/b)^2\equiv t\pmod8.
\]
By \eqref{eq:g-coefficient}, a summand $a_{\overline g}\!\left(2^{2h}t(m/b)^2\right)$ can therefore be nonzero only if
\[
r=2h
\qquad\text{and}\qquad
u\equiv t\pmod8.
\]
Hence the reduced Shimura lift $\overline{\Sh_D(g)}$ vanishes unless \(r=2a\) for some \(a\ge0\) and \(u\equiv t\pmod8\), equivalently unless $j=4^a u$ as asserted. In that case, a  coefficient $a_{\overline{\Sh_D (g)}}(2^hm)$ can be nonzero only when $h=a$, proving the support statement.
\end{proof}

Therefore, only labels 
  \[   
j=4^a u,
\qquad a\ge0,\qquad u\ge1,\qquad u\equiv t\pmod8.
    \]
can contribute the reduced Shimura lift image. We group the corresponding Shimura lifts according to $a$.
    For each integer $a\ge0$ with $4^a\le J$, set
    \[
    B_a=\left\lfloor\frac{J}{4^a}\right\rfloor.
    \]
    For every \[
f=\sum_u\epsilon_u\delta^u\in \cF_t[B_a],
\]
choose an integer representative $\widetilde\epsilon_u\in\{0,1\}$ for  $\epsilon_u\in \F_2$, and define
\[
G_{a,f}:=\sum_u\widetilde\epsilon_u\,g_{4^a u}.
\]
Then $G_{a,f} \in\mathcal{H}_{\ell}\cap \Z[[q]]$, and its reduction modulo $2$ satisfies
\[
\overline{G_{a,f}}=f(q^{4^a}).
\]
This means that every index in $\operatorname{Supp}(\overline{G_{a,f}})$ has the $2$-adic valuation given by $2a$.
Define 
\begin{equation} \label{eq:Shimura-Phia}
\Phi_a(f):=\overline{\mathcal S_D(G_{a,f})}.
\end{equation}
By \eqref{eq:Shimura}, reduction of the Shimura lift $\Sh_D$ depends linearly on the reduced Fourier coefficients, so $\Phi_a$ is a well-defined $\mathbb F_2$-linear map:
\[
\Phi_a: \cF_t[B_a] \to \F_2[[q]].
\]
Note that  images of $\Phi_a$ do not necessarily land in $\cF$.
Moreover, from \eqref{eq:Shimura-Phia} 
\begin{equation*} 
    \dim_{\C} \operatorname{span} \{\Sh_D(G_{a,f})\}_{f\in \cF_t[B_a]}\ge \rank_{\F_2} \Phi_a|_{\cF_t[B_a]}.
\end{equation*}

Applying Lemma \ref{lem:nonzero-j} and its proof to each $g_{4^au}$ in $G_{a,f}$, we obtain the following. If $n\ne 2^a m$ for $m$ odd then $a_{\Phi_a(f)}(n)=0$; if $n=2^am$ for $m$ odd, then $a_{f(q^{4^a})}(4^a m)=a_f(m)$, and by \eqref{eq:reduce-Shimura}
\begin{equation} \label{eq:Phi-a-final}
a_{\Phi_a(f)}(n)
=a_{\Phi_a(f)}(2^a m)=
\sum_{\substack{b\mid m\\(b,t)=1}}a_{f(q^{4^a})}(t(2^am/b)^2)=\sum_{\substack{b\mid m\\(b,t)=1}}a_{f}(t(m/b)^2).
\end{equation}

For vectors $z=(z(m))_{m\ge1,\,{\rm odd}}\in \mathscr{S}$ in \eqref{eq:At-def}, define linear maps $C_t:\mathscr{S}\to\mathscr{S}$ and $\iota_a:\mathscr{S}\to \F_2[[q]]$ by
\begin{equation} \label{eq:Ct-iota}
(C_tz)(m)
=
\sum_{\substack{b\mid m\\(b,t)=1}}z(m/b), \qquad \iota_a(z)=\sum_{m\,{\rm odd} }z(m)q^{2^am}\in\F_2[[q]].
\end{equation}
By \eqref{eq:At-def} and \eqref{eq:Phi-a-final}, on $\cF_t[B_a]$
\[
\Phi_a=\iota_a\circ C_t\circ \mathscr A_t.
\]

\begin{lemma} \label{lem:Phi-At}
For each integer $a\ge0$ with $4^a\le J$, define
\[
V_a:=\Phi_a(\cF_t[B_a])=\operatorname{span}_{\F_2}\left\{ \overline{\Sh_D(G_{a,f})}: f\in \cF_t[B_a]\right\}.
\]
Then the following statements hold.\\
(1) The map $C_t$ is invertible, and each map $\iota_a$ is injective. In particular,
\[
\dim_{\F_2}V_a=
\operatorname{rank}_{\mathbb F_2}
\bigl(\mathscr A_t|_{\cF_t[B_a]}\bigr).
\]
(2) Every element of $(V_a$ is supported on indices $n$ satisfying $v_2(n)=a$. Consequently, the sum of the subspaces $V_a$ inside $\F_2[[q]]$ is direct.:
\[
\sum_{\substack{a\ge0\\4^a\le J}}V_a
=
\bigoplus_{\substack{a\ge0\\4^a\le J}}V_a.
\]
\end{lemma}
\begin{proof}
(1) Given a sequence $w=(w(m))_{m\ge1,\;m\text{ odd}}$, the equation $C_tz=w$ determines $z$ uniquely by the recursion
\[
z(m)
=
w(m)-
\sum_{\substack{b\mid m,\,b>1\\(b,t)=1}}
z(m/b),
\qquad m\ge1\text{ odd}.
\]
 Hence $C_t$ is invertible by induction. The injectivity of $\iota_a$ follows directly from its definition. The factorization
\[
\Phi_a=\iota_a\circ C_t\circ \mathscr A_t
\]
therefore gives the desired dimension identity in (1).

(2) By the definition of $\iota_a$, every element of $V_a$ is supported on indices of the form $2^am$ with $m$ odd. These sets of indices are disjoint for distinct $a$. Hence the sum of the subspaces $V_a$ is direct.
\end{proof}

Since the forms $\Sh_D(G_{a,f})$  have integral Fourier coefficients and belong to $\cN_{D,k}$, reduction modulo $2$, Lemma \ref{lem:Phi-At}, and Proposition \ref{prop:loss} give
\begin{align}
\dim_{\C}\cN_{D,k}
&\ge
\dim_{\mathbb F_2}
\left(\bigoplus_{\substack{a\ge0\\4^a\le J}}V_a\right) \nonumber \\
&=
\sum_{\substack{a\ge0\\4^a\le J}}
\operatorname{rank}_{\mathbb F_2}
\bigl(\mathscr A_t|_{\mathcal F_t[B_a]}\bigr) \nonumber \\
&\ge
\sum_{\substack{a\ge0\\4^a\le J}}
\bigl(M_t(B_a)-\nu_tL(B_a)\bigr). \label{eq:finitelower} 
\end{align}

The next task is to give an estimate on the last sum in \eqref{eq:finitelower}.  Let $r_t\in\{1,3,5,7\}$ be the least positive residue of $t$ modulo $8$.
For any $B\ge0$, recall \eqref{eq:Mt}
\[
 M_t(B)=\#\{1\le u\le B:u\equiv t\pmod8\}=\left\lfloor\frac{B+8-r_t}{8}\right\rfloor.
\]
Since Theorem \ref{thm:odd-twisted} in the case $J=0$ can be easily verified,  we assume $J\ge1$.
Properties of the floor function yield
\begin{equation} \label{eq:Mt-bound}
 M_t(B_a)=M_t\left(\left\lfloor\frac J{4^a}\right\rfloor\right)=\left\lfloor\frac{J}{8\cdot4^a}+\frac{8-r_t}{8}\right\rfloor
 \ge\frac{J}{8\cdot4^a}-1.   
\end{equation}
The geometric series identity
\[
\sum_{a=0}^{\lfloor\log_4J\rfloor}4^{-a}
=
\frac{1-4^{-(\lfloor\log_4J\rfloor+1)}}{1-\frac14}
=
\frac43\left(1-4^{-(\lfloor\log_4J\rfloor+1)}\right),
\]
together with \eqref{eq:Mt-bound}, yields
\begin{align}
\sum_{a=0}^{\lfloor\log_4J\rfloor}M_t(B_a)
&\ge
\frac{J}6-\frac{J}{6\cdot4^{\lfloor\log_4J\rfloor+1}}-(\lfloor\log_4J\rfloor+1) \nonumber\\
 &\ge\frac J6-\frac16-(\lfloor\log_4J\rfloor+1)\nonumber \\
 &\ge\frac{J}{6}-\log_4J-\frac{7}{6}. \label{eq:countlower}
\end{align}
On the other hand, \eqref{eq:nilbound} gives
\begin{equation}\label{eq:totalloss}
 \nu_t\sum_{a=0}^{\lfloor\log_4J\rfloor}L(B_a)
 \le\frac32\nu_t\sqrt J\sum_{a\ge0}2^{-a}
 =3\nu_t\sqrt J.
\end{equation}
Thus, \eqref{eq:finitelower} yields
\begin{equation}\label{eq:Jbound}
 \dim_\C\cN_{D,k}\ge
 \frac J6-3\nu_t\sqrt J-\log_4J-\frac76.
\end{equation}
Here $J=k/6+O(1)$ and  $\nu_t$ in \eqref{eq:nut} depends only on $t=|D|$. This proves
\eqref{eq:mainasymp}.

For the stated explicit version, when $k\ge20$ we have $J\ge1$ and
\[
 \frac{k}{6}-\frac{10}{3}\le J\le\frac{k}{6}.
\]
Therefore
\begin{equation*} 
 \dim_\C\cN_{D,k}\ge
 \frac{k}{36}-3\nu_t\sqrt{k/6}-\log_4k-3.
\end{equation*}
By \eqref{eq:nuheight}, we have
$3\nu_t\sqrt{k/6}<2\sqrt{tk}$, which proves
\eqref{eq:explicitmain}.

This completes the proof of Theorem~\ref{thm:odd-twisted}.

\section{A sharper bound for \texorpdfstring{$D=1$}{D=1}} \label{sec:D1}

Now assume $D=1$, and thus $\ell$ is even.
We refine  the construction in Section \ref{sec:integral-form} to obtain a full integral basis for $\cH_{\ell}$, and thus improve the lower bound for $\dim_{\C}\cN_{1,k}$.

In addition to $U_6$, define
\begin{equation*}
 U_8=\frac1{12}[A_6,\theta]_1\in S^+_{17/2}(4),
 \qquad H=E_2(4z)\theta-6\frac{1}{2\pi i}\frac{d\theta}{dz}\in M^+_{5/2}(4).
\end{equation*}
The form $H$, which is essentially the Serre derivative of $\theta$, was first constructed in \cite[Section~4]{Cohen1975}. 
It is straightforward to check that $U_8$ and $H$ have integer coefficients, and
\begin{equation*}
 U_8=q+O(q^4),\quad H=1+O(q),\qquad
 \overline U_8=\delta,\quad\overline H=1.
\end{equation*}

If $\ell\equiv0\pmod4$, use all forms
\begin{align*}
 g_{4v}&=\Delta_4^v A_4^{(\ell-12v)/4}\theta,
 &&v\ge1,\quad 12v\le\ell,\\
 g_{4v+1}&=\Delta_4^v A_4^{(\ell-8-12v)/4}U_8,
 &&v\ge0,\quad 12v+8\le\ell.
\end{align*}

If $\ell\equiv2\pmod4$, use all forms
\begin{align*}
 g_{4v}&=\Delta_4^v A_4^{(\ell-2-12v)/4}H,
 &&v\ge1,\quad 12v+2\le\ell,\\
 g_{4v+1}&=\Delta_4^v A_4^{(\ell-6-12v)/4}U_6,
 &&v\ge0,\quad 12v+6\le\ell.
\end{align*}
Every form lies in $\cH_\ell\cap\Z[[q]]$. The number of  labels $j=4v$ or $4v+1$ equals 
\[d=\lfloor\ell/6\rfloor=\dim\cH_{\ell}=\dim S_{k}(1).\] In fact, these labels are the first $d$ positive integers congruent to $0$ or $1$
modulo $4$. More precisely, the set of labels is
\begin{equation}\label{eq:IM}
 \{1,4,5,8,9,12,\ldots,M_d\},\qquad
 M_d=2d-(d\bmod2).
\end{equation}
This can be seen by a direct count in the six possible even residue classes of $\ell\pmod{12}$. For every label $j$ in the above construction,
\begin{equation*} 
 g_j=q^j+O(q^{j+1}),\qquad\overline g_j=\delta^j.
\end{equation*}
Their distinct leading orders show they are linearly independent in $\cH_{\ell}$. Since their number equals $d=\dim \cH_\ell$, they form a basis of $\cH_\ell$. Moreover, their leading coefficients are all $1$; successive comparison of these coefficients shows that every element of $\cH_\ell\cap\Z[[q]]$ is an integral linear combination of the $g_j$. Thus they form a $\Z$-basis of $\cH_\ell\cap\Z[[q]]$.

Instead of using the cutoff in \eqref{eq:J} we let $J=M_d$  be defined in \eqref{eq:IM}. Analogously, for each integer $a\ge0$ with $4^a\le J=M_d$, let
    \[
    B_a=\left\lfloor\frac{J}{4^a}\right\rfloor.
    \]

Since $\nu_1=0$, the inequality \eqref{eq:finitelower} for $D=t=1$  gives
\begin{equation}\label{eq:D=11rank}
 \dim_{\C}\cN_{1,k}\ge  \sum_{4^a\le J}
 M_1(B_a)=:N(J),
\end{equation}
where by  \eqref{eq:Mt}
\[M_1(B_a)=\left\lfloor\frac{B_a+7}{8}\right\rfloor.\]

\begin{lemma}
If $J=0$ then $N(0)=0$. If $J\ge1$ then
\begin{equation} \label{eq:countD1}
 6N(J)-J\ge3.
\end{equation}
\end{lemma}
\begin{proof} 
From its definition
\[
N(J):=
\sum_{a\ge0}
\left\lfloor
\frac{\lfloor J/4^a\rfloor+7}{8}
\right\rfloor,
\qquad N(0)=0.
\]
Separating the $a=0$ term and shifting the remaining indices we get the recurrence 
\begin{equation}\label{eq:Nrec}
 N(J)=\left\lfloor\frac{J+7}{8}\right\rfloor+
       N\left(\left\lfloor\frac J4\right\rfloor\right).
\end{equation}

Let $G(J)=6N(J)-J$. Writing $J=8a+r$, $0\le r<8$, the recurrence \eqref{eq:Nrec} gives
\begin{equation*} 
 G(J)=G\left(\left\lfloor \frac J4\right\rfloor\right)+c_r,\qquad
 (c_0,\ldots,c_7)=(0,5,4,3,3,2,1,0).
\end{equation*}
Every increment $c_r$ is nonnegative, and
\[
G(1)=5,\qquad G(2)=4,\qquad G(3)=3.
\] 
These values establish the claim for $1\le J\le3$. For $J\ge4$, we have $1\le\lfloor J/4\rfloor<J$, and the recurrence \eqref{eq:Nrec}, together with $c_r\ge0$, completes the induction.
\end{proof}
Since $J=M_d=2d$ or $2d-1$, inequality \eqref{eq:countD1} implies $N(J)>d/3$. As $N(J)$ is an
integer and $d=\lfloor k/12\rfloor$, inequality \eqref{eq:D=11rank} yields
\[
 \dim_{\C}\cN_{1,k}\ge N(J)\ge\left\lfloor \frac{d}3\right\rfloor+1
 =\left\lfloor\frac{k}{36}\right\rfloor+1.
\]
This proves
Theorem~\ref{thm:untwisted}.

\section{The case when \texorpdfstring{$D$}{D} is even} \label{sec:evenD}

Finally, we assume $D$ is even, and  briefly describe how to adjust the arguments for odd $D$ to accommodate the even $D$ case.

Write $|D|=2^s t$ as in \eqref{eq:factorD}. Let $J$ be given in \eqref{eq:J} and define for $a\ge0$
\begin{equation*}
 J_s:=\left\lfloor\frac{J}{2^s}\right\rfloor,\qquad
 B_a:=\left\lfloor\frac{J}{2^s4^a}\right\rfloor
     =\left\lfloor\frac{J_s}{4^a}\right\rfloor.
\end{equation*}
The labels $j$ for the $4$-layer $a$ to be used here are
\begin{equation*}
 j=2^s4^a u\le J,\qquad u\equiv t\pmod8.
\end{equation*}
They are all divisible by $4$, because $s\ge2$, so the construction of $g_j$ (with $4\mid j$) in
Section~\ref{sec:integral-form} applies for either sign of $D$.

As in Section~\ref{sec:independence}, for
\begin{equation*}
 f(q)=\sum_{\substack{1\le u\le B_a\\u\equiv t\ (8)}}
\epsilon_u\delta(q)^u\in\cF_t[B_a],
\end{equation*}
 set
\begin{equation*}
 G_{a,f}=\sum_u\widetilde\epsilon_u\,g_{2^s4^a u}
       \in\cH_\ell\cap\Z[[q]].
\end{equation*}
Then Frobenius in characteristic $2$ gives
\begin{equation}
 \overline{G_{a,f}}(q)=f(q^{2^s4^a}).
 \label{eq:Frob-layer}
\end{equation}

Define the $\F_2$-linear map
\begin{equation*}
 \Phi_a:\cF_t[B_a]\longrightarrow q\F_2[[q]],\qquad
 \Phi_a(f)=\overline{\Sh_{D}(G_{a,f})}.
\end{equation*}

For even $D$, $\chi_D(b)=0$ if $b$ is even; for odd $b$,
$\chi_D(b)\bmod2$ is $1$ exactly when $(b,t)=1$. Reducing the Shimura lift formula
\eqref{eq:Shimura} gives
\begin{equation}
 a_{\Phi_a(f)}(n)
 =\sum_{\substack{b\mid n,\, b\text{ odd}\\(b,t)=1}}
    a_{f(q^{2^s4^a})}\bigl(2^s t(n/b)^2\bigr).
 \label{eq:reduced-general}
\end{equation}
Since $f\in\cF_t[B_a]$ is supported on odd indices, every nonzero coefficient of
$f(q^{2^s4^a})$ has index of exact $2$-adic valuation $s+2a$.
For each  divisor $b$ in \eqref{eq:reduced-general},
\[
 v_2\bigl(2^s t(n/b)^2\bigr)=s+2v_2(n).
\]
It follows that
\begin{equation*}
 a_{\Phi_a(f)}(n)=0\qquad\text{unless }\quad v_2(n)=a.
\end{equation*}
At $n=2^a m$ with $m$ odd, 
\eqref{eq:Frob-layer} yields the exact identity
\begin{equation*}
 \displaystyle
 a_{\Phi_a(f)}(2^a m)
 =\sum_{\substack{b\mid m\\(b,t)=1}}a_f\bigl(t(m/b)^2\bigr).
\end{equation*}
This is the same  as formula \eqref{eq:Phi-a-final}, and
only the labels and the $B_a$'s have changed. Thus, analogous to \eqref{eq:finitelower}, we obtain
\begin{equation*}
 \displaystyle
 \dim_{\C} \cN_{D,k}\ge
 \sum_{\substack{a\ge0\\4^a\le J_s}}\left[
  M_t\!\left(\left\lfloor \frac{J_s}{4^a}\right\rfloor\right)
  -\nu_tL\!\left(\left\lfloor \frac{J_s}{4^a}\right\rfloor\right)\right].
\end{equation*}

For sufficiently large $k$, we have $J_s\ge1$, and the estimates of Section 4 apply. 
Applying the estimates \eqref{eq:countlower} and \eqref{eq:totalloss} with $J$ replaced by $J_s$, we obtain the following bound from \eqref{eq:Jbound}
\begin{equation*}
 \displaystyle
 \dim_{\C}\cN_{D,k}\ge\frac{J_s}6-3\nu_t\sqrt{J_s}
                 -\log_4J_s-\frac76.
\end{equation*}
As $J=k/6+O(1)$, $\nu_t$ is fixed and 
\[
J_s=\frac{k}{6\cdot 2^s}+O(1),
\]
we obtain
\begin{equation*}
 \dim_{\C}\cN_{D,k}\ge\frac{k}{36\cdot2^s}
   -\frac{3\nu_t}{\sqrt{6\cdot2^s}}\sqrt k
   -O_D(\log k).
\end{equation*}
This yields \eqref{eq:even} and thus proves Theorem \ref{thm:even-twisted}.

\section*{Acknowledgments}
The author’s research is partially supported by Simons Foundation grant MPS-TSM-00007911.

\bibliographystyle{plain}
\bibliography{reference}

\end{document}